%% file: main.tex
\documentclass[11pt,a4paper]{article}
\usepackage[T1]{fontenc}
\usepackage[utf8]{inputenc}
\usepackage{lmodern}
\usepackage[margin=27mm,headheight=15pt]{geometry}
\usepackage{amsmath,amssymb,amsthm,mathrsfs,mathtools}
\usepackage{enumitem,booktabs,tabularx,array,xcolor,fancyhdr}
\usepackage{tikz,float}
\usetikzlibrary{arrows.meta,positioning}
\usepackage[colorlinks=true,linkcolor=blue!45!black,citecolor=blue!45!black,urlcolor=blue!45!black]{hyperref}
\numberwithin{equation}{section}
\newtheorem{theorem}{Theorem}[section]
\newtheorem{lemma}[theorem]{Lemma}
\newtheorem{proposition}[theorem]{Proposition}
\newtheorem{corollary}[theorem]{Corollary}
\theoremstyle{definition}
\newtheorem{definition}[theorem]{Definition}
\theoremstyle{remark}
\newtheorem{remark}[theorem]{Remark}

\setlist{nosep,leftmargin=2.5em}
\tikzset{resultbox/.style={draw=black!60,rounded corners=2pt,align=center,
text width=0.83\textwidth,inner xsep=8pt,inner ysep=6pt,font=\small},
resultarrow/.style={-{Latex[length=2mm]},thick,draw=black!65}}
\hypersetup{pdftitle={Comparison for degenerate Hamilton-Jacobi-Bellman equations with weighted relaxed boundary conditions},pdfauthor={Xun Zhu}}
\title{Comparison for degenerate Hamilton--Jacobi--Bellman equations with weighted relaxed boundary conditions}
\author{Xun Zhu\\[3pt]
\small School of Mathematical Sciences, Beijing Normal University\\
\small Beijing 100875, China\\
\small\href{mailto:202431130041@mail.bnu.edu.cn}{202431130041@mail.bnu.edu.cn}}
\date{}
\begin{document}
\maketitle
\begin{abstract}
We study a dynamic boundary problem at the zero endpoint for a degenerate parabolic Hamilton--Jacobi--Bellman equation on the half-line with an absolute-value Hamiltonian. When the drift coefficient vanishes at zero, tests with an ordinary finite spatial slope may lose the drift term in the boundary limit; the scale of the tests therefore affects both the interpretation of the dynamic boundary relation and comparison. Under asymptotic power-law assumptions, we choose weighted tests according to the degeneracy order of the drift. The interior supersolution property of the degenerate second-order equation yields a constraint on the time slope and weighted spatial slope at the boundary. Combined with the prescribed dynamic relation, this constraint gives an effective boundary condition. Under weighted coefficient difference estimates and monotonicity assumptions on the boundary function, we prove comparison, and hence at most one solution, in a continuous class allowing arbitrary finite polynomial growth at infinity. The second-order interior term is retained, and the result includes transformed diffusion coefficients that vanish more slowly than the square of the distance to the boundary, beyond the quadratic boundary bound in existing degenerate second-order effective-boundary theorems. A counterexample with common initial data shows that ordinary boundary tests which omit the weighted drift information define a different boundary problem and may fail to yield comparison.
\end{abstract}
\input{sections/01_introduction}
\input{sections/02_assumptions}
\input{sections/03_weighted_framework}
\input{sections/04_natural_boundary}
\input{sections/05_comparison}
\input{sections/06_counterexamples}
\input{sections/07_discussion}
\input{acknowledgements}
\input{ai_statement}
\input{references}

\end{document}

%% file: sections/01_introduction.tex
\section{Introduction}\label{sec:intro}
\subsection{Background and related work}
We study the degenerate parabolic Hamilton--Jacobi--Bellman (HJB) equation on the half-line with a dynamic boundary relation,
\begin{equation}\label{eq:problem}
\begin{cases}
u_t-a(x)u_{xx}-b(x)|u_x|=0,&0<t<T,\ x>0,\\
F_{\rm bc}(t,u(t,0),u_t(t,0))=0,&0<t<T,\\
u(0,x)=g(x),&x\ge0.
\end{cases}
\end{equation}
The boundary equality is initially formal and will be interpreted through weighted relaxed tests. In $F_{\rm bc}(t,r,p)$, $r$ is the boundary value and $p$ is the time slope of a test function; differentiability of the solution is not assumed. Near zero, the coefficients satisfy
\begin{equation}\label{eq:intro-powers}
a(x)\sim A_0x^\alpha,\qquad b(x)\sim B_0x^\beta,\quad
A_0,B_0>0,\quad0\le\beta<1,\quad\alpha>\beta+1.
\end{equation}
Here $\sim$ means that the ratio tends to one. The absolute-value term has the control representation
\[
a(x)X+b(x)|q|=\sup_{\vartheta\in[-1,1]}
\{a(x)X+\vartheta b(x)q\}.
\]
The fixed control parameters $\vartheta=1$ and $\vartheta=-1$ give the linear diffusion operators
\[
\mathcal L_+=a(x)\partial_{xx}+b(x)\partial_x,\qquad
\mathcal L_-=a(x)\partial_{xx}-b(x)\partial_x.
\]
Feller's theory classifies the endpoints of a fixed linear diffusion by scale and speed integrals \cite{Feller1952,KarlinTaylor}. Under \eqref{eq:intro-powers}, the diffusions generated by $\mathcal L_+$ and $\mathcal L_-$ have, respectively, an entrance and an exit boundary at zero; the calculation is given in Section~\ref{sec:assumptions}. These entrance and exit types refer to the Feller classification at zero of the linear diffusions under the specified fixed controls. Our concern is how a prescribed dynamic relation combines with the nonlinear interior equation to determine the boundary condition.

The scale of the tests is essential. For instance, when the drift vanishes like the square root of the distance to zero, its contribution tends to zero on ordinary tests with finite slope, whereas tests at the square-root scale retain a nonzero drift contribution. Simply setting the degenerate coefficients equal to zero at the endpoint can therefore change the boundary problem. We choose a coordinate according to the drift degeneracy order and prove comparison using a test class that retains the boundary drift.

The linear theory of degenerate second-order equations is treated in \cite{OleinikRadkevich}. Standard viscosity comparison tools can be found in \cite{Lions1983II,CIL1992,FlemingSoner}, and growth control on unbounded domains in \cite{Ishii1984,DaLioLey2006,KoikeLey2011}. For singular or degenerate HJB equations, Amadori~\cite{Amadori2007} and Castorina, Cesaroni, and Rossi~\cite{CastorinaCesaroniRossi2016} establish comparison without boundary data by using divergent boundary barriers or inward-pointing conditions uniform over all controls. Viscosity comparison with dynamic boundary conditions is studied by Elliott, Giga, and Goto~\cite{ElliottGigaGoto2003}. Effective boundary conditions for degenerate second-order equations are developed by Imbert and Nguyen~\cite{ImbertNguyen2017}; relaxation and effective boundary conditions for first-order equations are studied in \cite{ImbertMonneau2017,Guerand2017,ForcadelImbertMonneau2024}. These works provide methods for obtaining effective boundary conditions. Their application here nevertheless requires checking the structural assumptions on the second-order degeneracy rate, the dynamic boundary function, and boundary contact tests.

Our two main results are the effective boundary characterization in Proposition~\ref{prop:effective-boundary} and comparison on the whole half-line in Theorem~\ref{thm:fourth-comparison}. The former derives a one-sided slope constraint at zero from the interior supersolution property, retaining the degenerate second-order term, and combines it with the prescribed dynamic relation to identify the effective form of the weighted relaxed condition. The latter establishes comparison between continuous subsolutions and supersolutions under monotonicity of the boundary function, weighted coefficient difference estimates, and growth conditions. The range includes transformed diffusion coefficients that vanish more slowly than the square of the boundary distance and dynamic boundary relations independent of the spatial gradient. A counterexample with common initial data for ordinary tests further shows that retaining the weighted drift information affects both the definition of the boundary problem and comparison. The precise differences from existing hypotheses and the limitations are discussed in Section~1.3. We first state all assumptions and main results.

\subsection{Assumptions and main results}
\subsubsection{Common assumptions and quantitative conditions}
Write
\[
 Q_T=(0,T)\times(0,\infty),\qquad
 E_T=[0,T)\times(0,\infty),\qquad
 \overline E_T=[0,T)\times[0,\infty).
\]
The overline here adds only the zero endpoint, not the terminal time $t=T$. The following assumptions specify, respectively, degeneracy near zero, interior regularity, coefficient bounds at infinity, and growth of the comparison functions. The dynamic boundary function and the weighted coefficient difference conditions are stated separately below.
\begin{enumerate}[label={\bfseries(H\arabic*)},leftmargin=3em]
 \item For every $x>0$, $a(x),b(x)>0$, and, as $x\downarrow0$,
 \begin{equation}\label{eq:near-zero-powers}
 a(x)\sim A_0x^\alpha,\qquad b(x)\sim B_0x^\beta,
 \qquad A_0,B_0>0,\quad 0\le\beta<1,\quad \alpha>\beta+1.
 \end{equation}
 \item $a,b$ are locally Lipschitz continuous on $(0,\infty)$. Thus, for every $K\Subset(0,\infty)$, there is $L_K>0$ such that
 \[
 |a(x)-a(\widehat x)|+|b(x)-b(\widehat x)|
 \le L_K|x-\widehat x|,\qquad x,\widehat x\in K.
 \]
 \item There are constants $C_a,C_b>0$ such that
 \begin{equation}\label{eq:far-coefficient-growth}
 a(x)\le C_a(1+x^2),\qquad b(x)\le C_b(1+x),\qquad x\ge1.
 \end{equation}
 \item For every $S\in(0,T)$, there is $K_S>0$ such that the comparison functions $\underline u,\overline u$ satisfy
 \[
 |\underline u(t,x)|+|\overline u(t,x)|\le K_S,
 \qquad 0\le t\le S,\quad 0<x\le1.
 \]
 \item For every $S\in(0,T)$, there are $C_S>0$ and a finite $p_S\ge0$ such that
 \begin{equation}\label{eq:solution-growth}
 |\underline u(t,x)|+|\overline u(t,x)|\le C_S(1+x^{p_S}),
 \qquad 0\le t\le S,\quad x\ge1.
 \end{equation}
\end{enumerate}
For initial data $g\in C([0,\infty))$, we require, including the initial corner,
\begin{equation}\label{eq:strong-initial}
 \underline u(0,x)\le g(x)\le\overline u(0,x),\qquad x\ge0.
\end{equation}
The drift degeneracy order defines the coordinate
\begin{equation}\label{eq:weighted-coordinate}
 s(x)=\int_0^x z^{-\beta}\,dz=\frac{x^{1-\beta}}{1-\beta},
 \qquad y=s(x),\qquad
 \chi(y)=s^{-1}(y)=\bigl((1-\beta)y\bigr)^{1/(1-\beta)}.
\end{equation}
To simplify the transformed operator, define the following coefficient functions of $y$:
\begin{equation}\label{eq:transformed-coefficients}
 \begin{aligned}
 \mathcal{A}(y)&=a(\chi(y))\chi(y)^{-2\beta},\\
 \mathcal{D}(y)&=\beta a(\chi(y))\chi(y)^{-\beta-1},\\
 \mathcal{B}(y)&=b(\chi(y))\chi(y)^{-\beta},
 \end{aligned}
 \qquad y>0.
\end{equation}
Extend them continuously by $\mathcal A(0)=\mathcal D(0)=0$ and $\mathcal B(0)=B_0$. To control transformed coefficient differences at contacts approaching zero, assume in addition that, for every $R>0$, there are $K_R>0$ and $\theta_R\in(1/2,1]$ such that, for $y,z\in[0,R]$,
\begin{align}
 |\sqrt{\mathcal{A}(y)}-\sqrt{\mathcal{A}(z)}|
 &\le K_R|y-z|^{\theta_R},
 \tag{Q1}\label{ass:weighted-diffusion}\\
 |\mathcal{B}(y)-\mathcal{B}(z)|
 &\le K_R|y-z|,
 \tag{Q2}\label{ass:weighted-hamiltonian}\\
 \bigl(\mathcal{D}(y)-\mathcal{D}(z)\bigr)(y-z)
 &\ge-K_R|y-z|^2.
 \tag{Q3}\label{ass:weighted-drift}
\end{align}
Local interior regularity controls contacts away from zero, whereas (Q1)--(Q3) extend the required difference estimates to the endpoint. Section~\ref{sec:assumptions} gives examples satisfying these conditions.

\subsubsection{The boundary function and weighted solutions}
The boundary relation is formally $F_{\rm bc}(t,u,u_t)=0$; its viscosity meaning is specified in Definition~\ref{def:relaxed} below. Here $F_{\rm bc}$ is independent of spatial derivatives. Assume that
\[
 F_{\rm bc}:[0,T)\times\mathbb R\times\mathbb R\longrightarrow\mathbb R
\]
is continuous and satisfies:
\begin{enumerate}[label={\bfseries(F\arabic*)},leftmargin=3em]
 \item For fixed $(t,p)$, $F_{\rm bc}(t,r,p)$ is nondecreasing in $r$.
 \item For fixed $(t,r)$, $F_{\rm bc}(t,r,p)$ is strictly increasing in $p$.
 \item For every $(t,r)$, there is a unique real number $h(t,r)$ such that $F_{\rm bc}(t,r,h(t,r))=0$.
\end{enumerate}
Consequently,
\begin{equation}\label{eq:root-sign}
 \begin{aligned}
 F_{\rm bc}(t,r,p)\le0&\ \Longleftrightarrow\ p\le h(t,r),\\
 F_{\rm bc}(t,r,p)\ge0&\ \Longleftrightarrow\ p\ge h(t,r).
 \end{aligned}
\end{equation}
The root function $h$ is continuous and nonincreasing in $r$, as proved in Lemma~\ref{lem:root}. For example, $F_{\rm bc}=p+f(r)-\ell(t)$ satisfies these assumptions when $f$ is continuous and nondecreasing and $\ell$ is continuous.

Set $v(t,y)=u(t,\chi(y))$. The transformed interior equation is
\begin{equation}\label{eq:intro-fourth-pde}
v_t-\mathcal A(y)v_{yy}+\mathcal D(y)v_y-\mathcal B(y)|v_y|=0.
\end{equation}
Write $\mathcal G(y,p,q,X)=p-\mathcal A(y)X+\mathcal D(y)q-\mathcal B(y)|q|$, where $p,q,X$ are the time derivative and the first and second spatial derivatives of a test function. Its boundary limit at finite derivative variables is $p-B_0|q|$. A weighted test in the original coordinate has the form $\phi(t,x)=\psi(t,s(x))$, with boundary weighted slope $q=\lim_{x\downarrow0}x^\beta\phi_x(t,x)=\psi_y(t,0)$; an ordinary boundary derivative is not required. Set
\[
 \Sigma_T=(0,T)\times[0,\infty),\qquad
 \Gamma_0=(0,T)\times\{0\},\qquad G(y)=g(\chi(y)).
\]
Boundary contact is understood relative to $\Sigma_T$: space is restricted to $y\ge0$, while contact at positive times is two-sided in time. Tests are $C^{1,2}$ functions on an ambient open neighborhood. Upper and lower contacts mean local maxima and minima, respectively; see Definition~\ref{def:test-contact} for the full definition.
\begin{definition}[Relaxed viscosity solutions of the transformed problem]\label{def:relaxed}
Let $\underline v\in\operatorname{USC}(\overline E_T)$ be locally bounded and satisfy $\underline v(0,y)\le G(y)$ for $y\ge0$. If $\psi$ touches $\underline v$ from above at $(t_0,y_0)\in\Sigma_T$, put $r=\underline v(t_0,y_0)$ and $(p,q,X)=(\psi_t,\psi_y,\psi_{yy})(t_0,y_0)$, and require
\begin{equation}\label{eq:relaxed-sub}
 \begin{cases}
 \mathcal G(y_0,p,q,X)\le0,&y_0>0,\\
 \min\{p-B_0|q|,F_{\rm bc}(t_0,r,p)\}\le0,&y_0=0.
 \end{cases}
\end{equation}
A function satisfying these conditions is a relaxed viscosity subsolution of the transformed problem.

Similarly, let $\overline v\in\operatorname{LSC}(\overline E_T)$ be locally bounded with $\overline v(0,y)\ge G(y)$. For tests touching from below, require
\begin{equation}\label{eq:relaxed-super}
 \begin{cases}
 \mathcal G(y_0,p,q,X)\ge0,&y_0>0,\\
 \max\{p-B_0|q|,F_{\rm bc}(t_0,r,p)\}\ge0,&y_0=0,
 \end{cases}
\end{equation}
where $r=\overline v(t_0,y_0)$. A continuous function that is both a subsolution and a supersolution is a relaxed viscosity solution and necessarily satisfies $v(0,y)=G(y)$. A function $u$ in the original coordinate is a weighted relaxed subsolution, supersolution, or solution when its transform $v(t,y)=u(t,\chi(y))$ has the corresponding property.
\end{definition}

\subsubsection{The effective boundary condition and main comparison theorem}
For $q^+=\max\{q,0\}$, define
\begin{equation}\label{eq:effective-H}
H(t,r,q)=\max\{h(t,r),B_0q^+\}.
\end{equation}
Every lower boundary test of a continuous interior supersolution satisfies $p\ge B_0q^+$. Combining this constraint with the prescribed boundary relation gives the following effective form.
\begin{proposition}[Effective conditions for boundary contact tests]\label{prop:effective-boundary}
Under (H1)--(H2) and (F1)--(F3), let $\underline v$ be a continuous relaxed subsolution and $\overline v$ a continuous relaxed supersolution. Requiring the relaxed subsolution condition at zero for all upper tests is equivalent to requiring
\begin{equation}\label{eq:effective-sub}
 p\le H(t_0,\underline v(t_0,0),q)
\end{equation}
for every test touching $\underline v$ from above at $(t_0,0)$.
Provided the interior supersolution property holds, requiring the relaxed supersolution condition at zero for all lower tests is equivalent to requiring
\begin{equation}\label{eq:effective-super}
 p\ge H(t_0,\overline v(t_0,0),q)
\end{equation}
for every test touching $\overline v$ from below at $(t_0,0)$.
\end{proposition}
\begin{theorem}[Comparison principle]\label{thm:fourth-comparison}
Suppose the coefficients satisfy the common assumptions \textup{(H1)--(H3)} and the weighted difference conditions \textup{(Q1)--(Q3)}, and the boundary function satisfies \textup{(F1)--(F3)}. Let
\(\underline u,\overline u\in C([0,T)\times[0,\infty))\)
be a weighted relaxed subsolution and supersolution, respectively, satisfying \textup{(H4)--(H5)} on every finite time interval. If
\begin{equation}\label{eq:fourth-initial-order}
 \underline u(0,x)\le g(x)\le\overline u(0,x),\qquad x\ge0,
\end{equation}
then
\[
 \underline u(t,x)\le\overline u(t,x),\qquad
 (t,x)\in[0,T)\times[0,\infty).
\]
\end{theorem}
The theorem gives at most one solution in the continuous growth class. The effective boundary condition contains both the dynamic root function and the weighted spatial slope. Continuity up to the boundary identifies boundary values with interior limits; (Q1)--(Q3) control coefficient differences up to zero. The boundary-jump example in Section~\ref{sec:weighted-framework} explains the role of continuity.

\begin{proposition}[Counterexample for ordinary tests]\label{prop:ordinary-counter}
Let \(0<\beta<1\), \(\alpha>\beta+1\), \(g\equiv0\), and
\[
F_{\rm bc}(t,r,p)=r+p-1.
\]
There exist coefficients \(a,b\) that are smooth and strictly positive in the interior, bounded at infinity, and equal to \(x^\alpha,x^\beta\), respectively, near zero, and a bounded continuous interior subsolution \(\underline u\) and supersolution \(\overline u\) with common initial data, such that comparison fails although the following ordinary boundary definition is satisfied: using ordinary \(C^{1,2}\) tests in \((t,x)\), impose, respectively, at \(x=0\),
\[
\min\{p,F_{\rm bc}(t,r,p)\}\le0,\qquad
\max\{p,F_{\rm bc}(t,r,p)\}\ge0.
\]
\end{proposition}
Ordinary tests and the weighted tests used here define different boundary problems; the zero supersolution in this counterexample is excluded by weighted tests. The restriction $0<\beta<1$ distinguishes the two test scales. When $\beta=0$, the coordinate is unchanged and the boundary drift already has a nonzero limit.

\subsection{Comparison with existing results and scope}
\subsubsection{Effective boundary structure and hypotheses}
To clarify the relation between Proposition~\ref{prop:effective-boundary} and existing relaxation theory, we first compare the effective structure for first-order equations, then the coefficient and boundary-function assumptions in degenerate second-order theorems. Here coercivity of a Hamiltonian means that, under the sign convention in use and with the remaining variables fixed, it tends to $+\infty$ as $|q|\to\infty$. For instance, for a constant boundary function independent of the gradient, \cite[Example~1.2]{ForcadelImbertMonneau2024} gives the effective form
\[
\max\{\mathfrak a,\mathscr H^-\},
\]
where $\mathfrak a$ is the prescribed threshold and $\mathscr H^-$ is the nonincreasing part of the boundary Hamiltonian. Condition~(3.1) in Section~3.1 of that work also permits a general boundary operator to depend on the unknown value. Its Theorems~1.1 and~3.14 concern first-order equations and require a coercive interior Hamiltonian; when the boundary function is not semi-coercive, weak continuity at the boundary is also used. Thus gradient-independent boundary functions and this maximum structure already have a precise first-order theoretical foundation.

To match that sign convention, set $w=-v$. Our boundary Hamiltonian is $\mathscr H(z)=B_0|z|$, its nonincreasing part is $B_0z^-$, and the effective condition becomes
\[
w_t+\max\{h(t,-w),B_0(w_y)^-\}=0.
\]
We establish this maximum structure, combining a one-sided Hamiltonian with a dynamic root function, for a problem with a degenerate second-order interior term.

Imbert and Nguyen~\cite{ImbertNguyen2017} study the relation between relaxed and strong effective conditions for degenerate parabolic equations on junction domains. Their Theorem~1.9 converts the relaxed condition into a strong effective condition under (F) and (L); Remark~1.10 explains that a single domain incident to the boundary gives a domain boundary problem. For a linear second-order term, their (F2) is equivalent in one dimension to the normal coefficient bound
\begin{equation}\label{eq:IN-quadratic}
\mathcal A(y)\le Cy^2\qquad\text{for sufficiently small }y\ge0.
\end{equation}
Indeed, applying their (F2) to $F(y,q,X)=-\mathcal A(y)X+\cdots$ and increasing the normal second-order variable by $\lambda$ yields $\lambda\mathcal A(y)\le C\lambda y^2$. Their (F3) requires coercivity of the interior operator in the gradient, while (F4) retains a quasiconvex Hamiltonian on the boundary. A general junction function must also satisfy strict normal monotonicity (L3) and the limiting conditions (L4)--(L5).

Our transformed second-order coefficient satisfies
\[
\mathcal A(y)\sim A_0(1-\beta)^{\kappa_{\rm d}}y^{\kappa_{\rm d}},\qquad
\kappa_{\rm d}=\frac{\alpha-2\beta}{1-\beta}>1.
\]
When $\beta+1<\alpha<2$, one has $1<\kappa_{\rm d}<2$, so \eqref{eq:IN-quadratic} fails. We derive the boundary constraint on interior supersolutions from $\mathcal A(y)/y\to0$ and continuity up to the boundary, and then control the comparison errors by (Q1)--(Q3). When $\alpha\ge2$, the transformed diffusion does satisfy a quadratic boundary bound. For all parameter values, however, our $F_{\rm bc}(t,r,p)$ is independent of the spatial gradient and therefore does not satisfy (L3) and (L4) for the general junction function in that work. Even when $\alpha\ge2$, its general junction theorem cannot be applied directly to the boundary relation considered here.

\subsubsection{Continuity, growth, and organization of the proofs}
Continuity up to the boundary, (F1)--(F3), (Q1)--(Q3), and the growth conditions at infinity jointly delimit our comparison result. Li, Shao, and Zhao~\cite{LiShaoZhao2025} consider H\"older diffusion and monotonicity-type drift conditions in the whole space, with their own solution classes, growth assumptions, and exponent relations. Our (Q1)--(Q3) are used to treat both interior contacts and contacts at zero. Jensen and Smears~\cite{JensenSmears2018} discuss the effects of boundary definitions, semijets, and continuity on comparison. We use the boundary-jump example in Section~\ref{sec:weighted-framework} to explain the continuity restriction, and Proposition~\ref{prop:ordinary-counter} to distinguish the problems defined by ordinary and weighted tests. The initial ordering \eqref{eq:strong-initial} includes the corner $(0,0)$. Assumption (H3), combined with a higher-order polynomial penalty, controls infinity and allows every finite growth exponent in (H5). On the critical line $\alpha=\beta+1$, the ratio $\mathcal A(y)/y$ no longer tends to zero. Dynamic relations involving the spatial gradient also require a new analysis of boundary contacts and structural conditions.

Section~\ref{sec:assumptions} computes the asymptotic endpoint classification of the fixed linear diffusions and verifies properties of the root function and examples of the coefficient assumptions. Section~\ref{sec:weighted-framework} proves coordinate consistency and records the semijet formulation. Section~\ref{sec:natural-boundary} derives the boundary constraint induced by interior supersolutions and the effective condition. Section~\ref{sec:fourth-comparison} proves comparison, and Section~\ref{sec:counterexamples} completes the counterexample. Section~\ref{sec:discussion} gives a supplementary calculation for a general drift-normalizing coordinate and its required coefficient conditions.

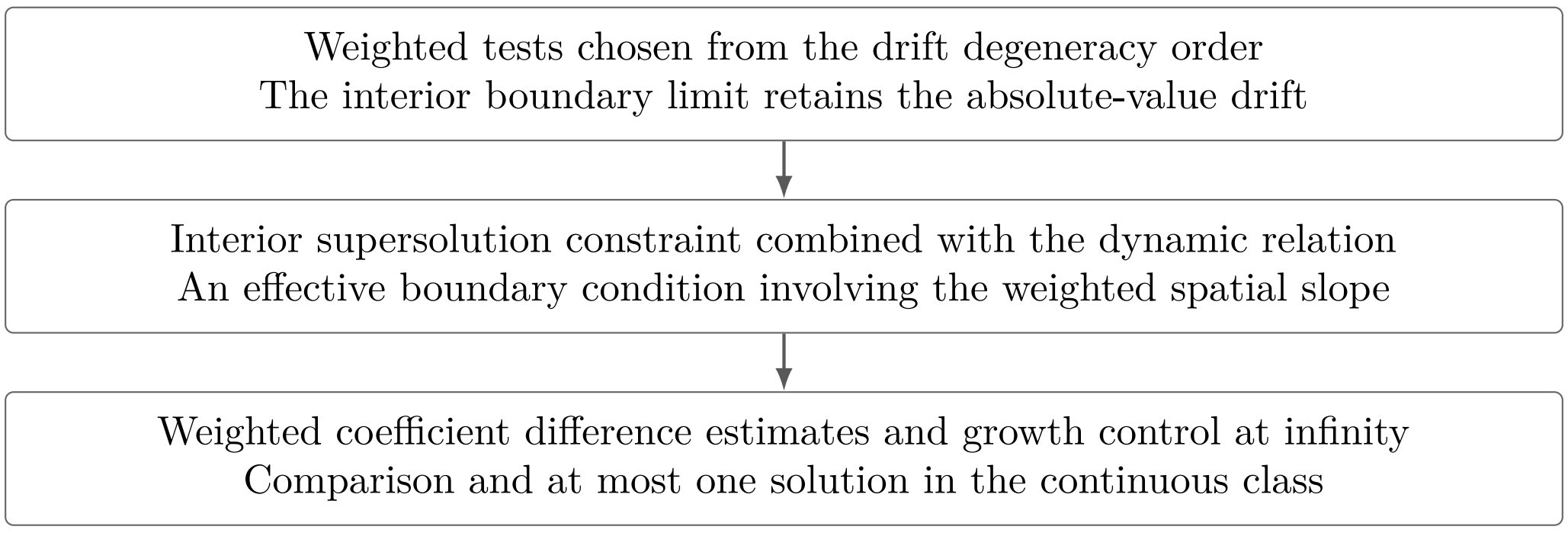
\begin{figure}[H]
\centering
\begin{tikzpicture}[node distance=5mm]
\node[resultbox] (a) {Weighted tests chosen from the drift degeneracy order\\The interior boundary limit retains the absolute-value drift};
\node[resultbox,below=of a] (b) {Interior supersolution constraint combined with the dynamic relation\\An effective boundary condition involving the weighted spatial slope};
\node[resultbox,below=of b] (c) {Weighted coefficient difference estimates and growth control at infinity\\Comparison and at most one solution in the continuous class};
\draw[resultarrow] (a)--(b);\draw[resultarrow] (b)--(c);
\end{tikzpicture}
\caption{Test scales, effective boundary conditions, and comparison.}\label{fig:results}
\end{figure}

%% file: sections/02_assumptions.tex
\section{Endpoint classification of the fixed linear diffusions and verification of the assumptions}\label{sec:assumptions}

\subsection{Endpoint classification under asymptotic power laws}
Under (H1)--(H2), the diffusion generated by $\mathcal L_+=a\partial_{xx}+b\partial_x$ has an entrance boundary at zero, whereas the diffusion generated by $\mathcal L_-=a\partial_{xx}-b\partial_x$ has an exit boundary there.
To verify this classification, set $R(x)=\int_x^{r_0}b(z)/a(z)\,dz$.
The scale densities of these two linear diffusions may be chosen as $e^{R(x)}$ and $e^{-R(x)}$, respectively.
Since $b/a\sim(B_0/A_0)x^{\beta-\alpha}$, we have
$\int_x^{r_0}e^{R(z)}\,dz\sim(A_0/B_0)x^{\alpha-\beta}e^{R(x)}$ and
$\int_0^xe^{-R(z)}\,dz\sim(A_0/B_0)x^{\alpha-\beta}e^{-R(x)}$.
Both equivalences follow from L'H\^opital's rule by differentiating the proposed leading terms, using only $R'=-b/a$ and the asymptotic relation for $b/a$.
For the diffusion associated with $\mathcal L_+$, the total scale mass near zero is infinite and the total speed mass is finite, while the integrand in the entrance test is asymptotic to $B_0^{-1}x^{-\beta}$.
For the diffusion associated with $\mathcal L_-$, the total speed mass near zero is infinite and the total scale mass is finite, while the integrand in the accessibility test is likewise asymptotic to $B_0^{-1}x^{-\beta}$.
Because $\beta<1$, both classification integrals converge. The two fixed linear diffusions therefore have entrance and exit boundaries at zero, respectively \cite{Feller1952,KarlinTaylor}.
Here $r_0>0$ is a fixed small constant. The calculation retains the exact function $R$ and requires neither exact power-law coefficients nor power-law asymptotics for their derivatives.

\subsection{The boundary root function}
\begin{lemma}[Continuity and monotonicity of the root function]\label{lem:root}
The function $h$ is continuous and, for each $t$, nonincreasing in $r$.
\end{lemma}
\begin{proof}
Fix $(t_0,r_0)$ and write $p_0=h(t_0,r_0)$. For every $\varepsilon>0$, strict monotonicity gives
\[
 F_{\rm bc}(t_0,r_0,p_0-\varepsilon)<0<F_{\rm bc}(t_0,r_0,p_0+\varepsilon).
\]
By continuity, both strict inequalities persist when $(t,r)$ is sufficiently close to $(t_0,r_0)$.
Existence and uniqueness of the root then imply
$p_0-\varepsilon<h(t,r)<p_0+\varepsilon$, proving continuity of $h$.
If $r_1\le r_2$, then
\[
 F_{\rm bc}(t,r_1,h(t,r_2))\le F_{\rm bc}(t,r_2,h(t,r_2))=0.
\]
Using \eqref{eq:root-sign} once more gives $h(t,r_1)\ge h(t,r_2)$.
\end{proof}

The root-function formulation expresses the boundary inequalities as comparisons between the time slope and the finite threshold $h(t,r)$.
The preceding proof uses continuity and strict monotonicity of $F_{\rm bc}$.

\subsection{Examples for the weighted difference conditions}
For example, take $\beta=1/2$, $\alpha=2$, and, near zero, set
\[
 a(x)=x^2,\qquad b(x)=x^{1/2}(1+x^{1/4}).
\]
These coefficients satisfy (H1)--(H2), but
\[
 s(x)=2\sqrt x,\qquad \mathcal{B}(y)=1+\sqrt{y/2},\qquad
 \frac{|\mathcal{B}(y)-\mathcal{B}(0)|}{y}=\frac1{\sqrt{2y}}\longrightarrow\infty
 \quad(y\downarrow0).
\]
Thus \eqref{ass:weighted-hamiltonian} fails. Smoothly extending the coefficients to positive constants far from zero does not change this local conclusion.

On the other hand, for exact powers
$a(x)=A_0x^\alpha$, $b(x)=B_0x^\beta$ near zero, we have
\[
 \mathcal{A}(y)=A_0\chi(y)^{\alpha-2\beta},\qquad
 \mathcal{D}(y)=\beta A_0\chi(y)^{\alpha-\beta-1},\qquad \mathcal{B}(y)=B_0.
\]
In the variable $y=s(x)$, one may take
\[
 \theta=\min\left\{\frac{\alpha-2\beta}{2(1-\beta)},1\right\}>\frac12.
\]
Moreover, $\mathcal{D}$ is nondecreasing in $y$, so all three conditions hold.
More generally, if $a(x)/x^\alpha$ and $b(x)/x^\beta$, viewed as functions of $s(x)$, are Lipschitz near zero, their positive limits, (H1), and interior local regularity also yield the three conditions.
Thus the additional difference conditions include these Lipschitz perturbations, while the first example shows that they do not follow from leading-order asymptotics alone.

%% file: sections/03_weighted_framework.tex
\section{Weighted tests and the relaxed boundary problem}\label{sec:weighted-framework}

\subsection{Standard definition of one-sided boundary contact}
\begin{definition}[Test functions and upper and lower contacts]\label{def:test-contact}
Fix $(t_0,y_0)\in\Sigma_T$ and an open neighborhood $U\subset\mathbb R^2$ of this point.
A test function at the point is a function $\psi\in C^{1,2}(U)$; that is, $\psi$ is continuous and the derivatives $\psi_t,\psi_y,\psi_{yy}$ exist and are continuous on $U$.
For a function $w$ defined on $\Sigma_T$ and finite at the contact point, suppose that
$\psi(t_0,y_0)=w(t_0,y_0)$ and, for some neighborhood $V\subset U$ of the point,
\[
 w(t,y)\le\psi(t,y),\qquad (t,y)\in V\cap\Sigma_T.
\]
Then $\psi$ is said to touch $w$ from above at $(t_0,y_0)$, or to be an upper-contact test there.
Equivalently, $w-\psi$ has a local maximum of zero at the point relative to $\Sigma_T$.
If the inequality is reversed, so that $w\ge\psi$, then $\psi$ touches $w$ from below, or is a lower-contact test; equivalently, $w-\psi$ has a relative local minimum of zero.
The contact need not be strict. A constant may be added to a test to normalize a local extremum to zero.
\end{definition}

All positive-time local contacts in this section are understood in the sense of Definition~\ref{def:test-contact}.
At $y_0=0$, only values on the side $y\ge0$ are compared, so spatial contact is one-sided.
Since $t_0\in(0,T)$, temporal contact is still considered on both sides of $t_0$.
The test is defined on an ambient open neighborhood, while the solution and the contact inequalities are defined on the closed half-line.
Viscosity subsolutions are tested from above and supersolutions from below.

\subsection{The transformed equation and its boundary limit}

We use the coordinate and coefficient notation introduced in Section~\ref{sec:intro}.
For a function $u(t,x)$ in the original coordinate, set
\begin{equation}\label{eq:unknown-transform}
 v(t,y)=u(t,\chi(y)),\qquad u(t,x)=v(t,s(x)).
\end{equation}
For smooth functions, direct calculation gives
\[
 u_t=v_t,\qquad u_x=x^{-\beta}v_y,\qquad
 u_{xx}=x^{-2\beta}v_{yy}-\beta x^{-\beta-1}v_y.
\]
Thus the original interior equation corresponds to
\begin{equation}\label{eq:transformed-pde}
 v_t-\mathcal{A}(y)v_{yy}+\mathcal{D}(y)v_y-\mathcal{B}(y)|v_y|=0,
 \qquad (t,y)\in Q_T.
\end{equation}
We continue to use $Q_T$ for the same half-cylinder in the transformed coordinate.
To distinguish the interior operator from the boundary function $F_{\rm bc}$, write
\begin{equation}\label{eq:interior-G}
 \mathcal G(y,p,q,X)=p-\mathcal{A}(y)X+\mathcal{D}(y)q-\mathcal{B}(y)|q|,
 \qquad y>0.
\end{equation}
Throughout, $p$ denotes the time jet component, $q$ the first spatial component, and $X$ the second spatial component.

Since $\alpha>\beta+1$ and $0\le\beta<1$,
\[
 \alpha-2\beta=(\alpha-\beta-1)+(1-\beta)>0.
\]
Hence
\begin{equation}\label{eq:coefficient-boundary-limits}
 \mathcal{A}(y)\longrightarrow0,\qquad \mathcal{D}(y)\longrightarrow0,\qquad \mathcal{B}(y)\longrightarrow B_0
 \quad (y\downarrow0).
\end{equation}
Also,
\begin{equation}\label{eq:diffusion-over-y}
 \frac{\mathcal{A}(y)}{y}
 \sim (1-\beta)A_0\chi(y)^{\alpha-\beta-1}\longrightarrow0
 \quad(y\downarrow0).
\end{equation}
The latter relation controls the second-order error when a lower boundary contact is moved into the interior.

\begin{proposition}[Continuous extension of the interior operator]\label{prop:operator-extension}
At finite jet variables, the interior operator $\mathcal G$ has a unique continuous extension
\begin{equation}\label{eq:boundary-G}
 \mathcal G(0,p,q,X)=p-B_0|q|.
\end{equation}
The convergence is uniform on every compact set of $(p,q,X)$.
If upper semijets of an interior subsolution
\[
 (p_n,q_n,X_n)\in\mathcal P^{2,+}v(t_n,y_n),\qquad y_n>0,
\]
satisfy $(t_n,y_n,v(t_n,y_n),p_n,q_n,X_n)\to(t_0,0,v(t_0,0),p,q,X)$,
then $p-B_0|q|\le0$.
Lower semijets of an interior supersolution satisfy the corresponding reverse inequality.
\end{proposition}
\begin{proof}
For $|p|+|q|+|X|\le M$,
\[
 \left|\mathcal G(y,p,q,X)-(p-B_0|q|)\right|
 \le M\bigl(\mathcal{A}(y)+|\mathcal{D}(y)|+|\mathcal{B}(y)-B_0|\bigr)\to0.
\]
This proves the continuous extension and uniform convergence on compact jet sets.
Passing to the limit in the subsolution inequality
$\mathcal G(y_n,p_n,q_n,X_n)\le0$ gives the assertion.
The supersolution case is analogous.
\end{proof}

Proposition~\ref{prop:operator-extension} concerns boundary data realized by convergent interior jets.
General boundary tests need not belong to this class of limiting data.
For example, with $g\equiv c$ and $F_{\rm bc}(t,r,p)=p$, the constant function $v\equiv c$
solves the entire relaxed problem defined above. Yet, for every $M>0$,
$\psi(t,y)=c-My$ touches $v$ from below at zero, and
\[
 \mathcal G(0,0,-M,0)=-B_0M<0.
\]
This test satisfies the relaxed boundary condition, while the extended interior operator is strictly negative.

\subsection{Semijets and the piecewise operator}

To unify the test-function and doubling-variable formulations, denote by
$\mathcal P^{2,+}_{\Sigma_T}w(t_0,y_0)$ the relative parabolic superjet.
Its triples $(p,q,X)$ give the time derivative, first spatial derivative, and second spatial derivative; equivalently, they yield the expansion
\begin{align*}
 w(t,y)\le{}&w(t_0,y_0)+p(t-t_0)+q(y-y_0)
 +\tfrac12X(y-y_0)^2\\
 &+o\bigl(|t-t_0|+|y-y_0|^2\bigr),
 \qquad (t,y)\to(t_0,y_0)\text{ relative to }\Sigma_T.
\end{align*}
The subjet is defined by the reverse inequality, namely
$\mathcal P^{2,-}_{\Sigma_T}w=-\mathcal P^{2,+}_{\Sigma_T}(-w)$.
Closed semijets $\overline{\mathcal P}^{2,\pm}_{\Sigma_T}w$ are defined by simultaneous convergence of the realizing points, function values, and triples.

Define the piecewise operator
\begin{equation}\label{eq:piecewise-operator}
 \Lambda(t,y,r,p,q,X)=
 \begin{cases}
 \mathcal G(y,p,q,X),&y>0,\\
 F_{\rm bc}(t,r,p),&y=0.
 \end{cases}
\end{equation}
Denote its lower and upper semicontinuous envelopes by $\Lambda_*$ and $\Lambda^*$.
Continuity of the coefficients and $F_{\rm bc}$ gives
\begin{align}
 \Lambda_*(t,0,r,p,q,X)&=\min\{p-B_0|q|,F_{\rm bc}(t,r,p)\},
 \label{eq:lower-envelope}\\
 \Lambda^*(t,0,r,p,q,X)&=\max\{p-B_0|q|,F_{\rm bc}(t,r,p)\}.
 \label{eq:upper-envelope}
\end{align}
Both equal $\mathcal G$ in the interior.

\begin{proposition}[Semijet formulation]\label{prop:jet-definition}
The positive-time subsolution condition in Definition~\ref{def:relaxed} is equivalent to requiring, for every
$(t,y)\in\Sigma_T$ and every
$(p,q,X)\in\mathcal P^{2,+}_{\Sigma_T}\underline v(t,y)$,
\[
 \Lambda_*(t,y,\underline v(t,y),p,q,X)\le0.
\]
The supersolution condition uses subjets and $\Lambda^*\ge0$.
Both semijets may be replaced by their closures.
These conditions are always imposed together with the strong initial inequalities.
\end{proposition}
\begin{proof}
Equivalence between test functions and ordinary semijets follows from the definition of relative contact.
It remains to verify the closure assertion. For subsolutions, take a sequence realizing a closed superjet.
If the limit point is interior, the realizing points are eventually interior, and continuity passes $\mathcal G\le0$ to the limit.
If the limit point lies at zero, pass to a subsequence whose realizing points are all interior or all on the boundary.
Interior realization gives $p-B_0|q|\le0$, which implies \eqref{eq:lower-envelope}.
Boundary realization passes the minimum condition directly by continuity of $F_{\rm bc}$ and $\mathcal G(0,\cdot)$.
For supersolutions, use the interior limit $p-B_0|q|\ge0$ and the boundary maximum condition in the same way.
The converse follows because ordinary semijets are contained in their closures.
\end{proof}

\subsection{Weighted tests in the original coordinate and coordinate consistency}

Define the weighted differential operator
\begin{equation}\label{eq:weighted-derivative}
 D_\beta=x^\beta\partial_x.
\end{equation}
For $\phi(t,x)=\psi(t,s(x))$,
\begin{equation}\label{eq:weighted-chain-rule}
 D_\beta\phi=\psi_y,\qquad
 D_\beta^2\phi
 =x^{2\beta}\phi_{xx}+\beta x^{2\beta-1}\phi_x=\psi_{yy}.
\end{equation}
The ordinary derivative $\phi_x$ may have a singularity of order $x^{-\beta}$, while the weighted derivative still has a finite limit.
Requiring $\partial_s\phi=x^\beta\phi_x$ for every such test forces
$s'(x)=x^{-\beta}$; together with $s(0)=0$, this gives \eqref{eq:weighted-coordinate}.
The coordinate is determined by $s'(x)=x^{-\beta}$ and retains the boundary contribution of the degenerate drift on weighted tests.
Weighted tests below are precisely the pullbacks of standard test functions in the transformed coordinate.
They specify the original-coordinate boundary problem corresponding to the transformed equation.
For related reduced-test and effective-boundary methods, see \cite{Guerand2017,ImbertNguyen2017}.

When $\beta=0$, $s(x)=x$ and $\mathcal{D}(y)=0$, so weighted tests reduce to ordinary tests.
The boundary drift still has the nonzero limit $B_0$, however, and the boundary operator remains $p-B_0|q|$.
The boundary constraint induced by interior supersolutions and the comparison proof below also apply when $\beta=0$.
Only the counterexample in Section~\ref{sec:counterexamples}, in which ordinary finite slopes miss the degenerate drift, requires $0<\beta<1$.

\begin{definition}[Admissible weighted tests]\label{def:weighted-test}
Fix $(t_0,x_0)\in(0,T)\times[0,\infty)$.
For an ambient open neighborhood $U$ of $(t_0,s(x_0))$ and $\psi\in C^{1,2}(U)$, its local pullback
\begin{equation}\label{eq:weighted-test}
 \phi(t,x)=\psi(t,s(x))
\end{equation}
is an admissible weighted test at the point in the original coordinate.
It need not belong to the ordinary $C^{1,2}$ class at $x=0$.
Upper and lower contacts are given by the same local inequalities as in Definition~\ref{def:test-contact}, now relative to $(0,T)\times[0,\infty)$.
\end{definition}

Since $(t,x)\mapsto(t,s(x))$ is a homeomorphism, $\phi$ touches $u$ from above or below at $(t_0,x_0)$
if and only if $\psi$ has the same type of contact with $v$ at $(t_0,s(x_0))$.
For contact with $u$ at $(t_0,0)$, define the contact data by
\[
 r=u(t_0,0),\qquad p=\psi_t(t_0,0),\qquad
 q=\psi_y(t_0,0),\qquad X=\psi_{yy}(t_0,0).
\]
Here
\[
 q=\lim_{x\downarrow0}x^\beta\phi_x(t_0,x),
\]
so no ordinary boundary derivative $\phi_x(t_0,0)$, which may not exist, is needed.

The corresponding weighted semijets and their closures are defined by
\begin{equation}\label{eq:weighted-jets}
 \mathcal P^{2,\pm}_s u(t,x)
 :=\mathcal P^{2,\pm}_{\Sigma_T}v(t,s(x)),\qquad
 \overline{\mathcal P}^{2,\pm}_s u(t,x)
 :=\overline{\mathcal P}^{2,\pm}_{\Sigma_T}v(t,s(x)).
\end{equation}
For example, the superjet condition is equivalent to
\begin{align*}
 u(t,x)\le{}&u(t_0,x_0)+p(t-t_0)+q\{s(x)-s(x_0)\}
 +\tfrac12X\{s(x)-s(x_0)\}^2\\
 &+o\bigl(|t-t_0|+|s(x)-s(x_0)|^2\bigr).
\end{align*}

\begin{proposition}[Coordinate consistency of the weighted problem]\label{prop:coordinate-equivalence}
Let $u\in C(\overline E_T)$ and define $v$ by \eqref{eq:unknown-transform}.
Then $u$ is a subsolution, supersolution, or solution of the original interior equation with the weighted relaxed boundary condition
if and only if $v$ is the corresponding subsolution, supersolution, or solution of the transformed problem in Definition~\ref{def:relaxed}.
Initial data $u(0,x)=g(x)$ correspond to $v(0,y)=G(y)$, including the corner at zero.
On each finite time interval, growth of order at most $x^{p_S}$ in the original coordinate corresponds to growth of order at most $y^{p_S/(1-\beta)}$ in the transformed coordinate.
\end{proposition}
\begin{proof}
The map $(t,x)\mapsto(t,s(x))$ is a homeomorphism of the closed half-cylinder onto itself, preserving continuity, initial data, and local contact types.
The growth correspondence follows directly from $\chi(y)=((1-\beta)y)^{1/(1-\beta)}$.

In the interior, let $\psi$ touch $v$ from above at $(t_0,y_0)$ and set
$x_0=\chi(y_0)>0$, $\phi(t,x)=\psi(t,s(x))$.
Since $s$ is a smooth diffeomorphism in the interior, $\phi$ is an ordinary interior upper test for $u$, and
\[
 \phi_t=\psi_t,\qquad \phi_x=x^{-\beta}\psi_y,\qquad
 \phi_{xx}=x^{-2\beta}\psi_{yy}-\beta x^{-\beta-1}\psi_y.
\]
The original interior subsolution inequality therefore gives the subsolution inequality for \eqref{eq:transformed-pde}.
Conversely, for an original interior test $\phi$, set $\psi(t,y)=\phi(t,\chi(y))$.
Since
\[
 \chi'(y)=x^\beta,\qquad\chi''(y)=\beta x^{2\beta-1},
\]
we obtain
\[
 \psi_t=\phi_t,\quad\psi_y=x^\beta\phi_x,\quad
 \psi_{yy}=x^{2\beta}\phi_{xx}+\beta x^{2\beta-1}\phi_x,
\]
and hence
\[
 \mathcal{A}(s(x))\psi_{yy}-\mathcal{D}(s(x))\psi_y=a(x)\phi_{xx},\qquad
 \mathcal{B}(s(x))|\psi_y|=b(x)|\phi_x|.
\]
This recovers the original inequality. The supersolution case is analogous.

At zero the ordinary coordinate diffeomorphism is no longer available, but the homeomorphism still preserves relative contact.
By \eqref{eq:weighted-test}, weighted tests correspond exactly to transformed tests and have the same value, time component, and weighted spatial components.
The minimum/maximum conditions are therefore identical and pass in both directions.
\end{proof}

This proposition shows that coordinate consistency depends on the correspondence of the test classes.
In this paper, the formal relation
\[
 F_{\rm bc}(t,u,u_t)=0
\]
is implemented through weighted tests, which may have singular derivatives in the original coordinate when $\beta>0$.

\subsection{The role of continuity on the closed domain}

Definition~\ref{def:relaxed} permits semicontinuous sub- and supersolutions, but the comparison theorem further requires
$\underline u,\overline u\in C(\overline E_T)$.
Continuity identifies boundary values with interior traces and is used in the next section to derive a boundary constraint from the interior supersolution property.
For distinctions between continuous and semicontinuous comparison classes under different boundary definitions, see also \cite{JensenSmears2018}.
We give a boundary-jump counterexample under the present minimum/maximum definition.

For example, take $\beta=1/2$, $\alpha=2$, and
\[
 a(x)=\frac{x^2}{1+x^2},\qquad
 b(x)=\frac{\sqrt x}{1+\sqrt x},\qquad
 F_{\rm bc}(t,r,p)=p+1,\qquad g(x)=0.
\]
These coefficients satisfy (H1)--(H3).
In $y=2\sqrt x$, the functions $\sqrt{\mathcal{A}},\mathcal{B},\mathcal{D}$ are Lipschitz on every finite interval, so the additional difference conditions also hold.
Set
\[
 \underline u(t,x)=0,\qquad
 \overline u(t,x)=
 \begin{cases}0,&x>0,\\-t,&x=0.\end{cases}
\]
The subsolution is continuous and the supersolution is lower semicontinuous; both have the same initial data $g=0$ and equal the zero solution in the interior.
At the boundary, restriction of an upper test for the subsolution to $x=0$ gives $p=0$, so
$\min\{-B_0|q|,1\}\le0$.
A lower test for the supersolution gives $p=-1$, hence $F_{\rm bc}=0$, and the corresponding maximum condition holds.
Yet $\underline u(t,0)=0>-t=\overline u(t,0)$ for every $t>0$.
This example shows that continuity has a substantive role in the present comparison result.

%% file: sections/04_natural_boundary.tex
\section{Boundary constraint induced by interior supersolutions and the effective condition}\label{sec:natural-boundary}

We first prove that, if $\psi$ touches a continuous interior supersolution from below at $(t,0)$, with $p=\psi_t(t,0)$ and $q=\psi_y(t,0)$, then $p\ge B_0q^+$, where $q^+=\max\{q,0\}$.
Combined with the dynamic boundary condition, this gives an equivalent boundary expression for comparison.
The proof uses $\mathcal{A}(y)/y\to0$ to control the second-order error after moving the contact into the interior.

\begin{lemma}[Boundary constraint induced by interior supersolutions]\label{lem:natural-boundary}
Let $\overline v\in C(\overline E_T)$ be a viscosity supersolution of the transformed interior equation \eqref{eq:transformed-pde}. Fix $t_0\in(0,T)$, let $\psi\in C^{1,2}$ touch $\overline v$ from below at $(t_0,0)$, and put
\[
 p=\psi_t(t_0,0),\qquad q=\psi_y(t_0,0),\qquad X=\psi_{yy}(t_0,0).
\]
Then
\begin{equation}\label{eq:natural-constraint}
 p\ge B_0q^+,\qquad q^+=\max\{q,0\}.
\end{equation}
Only continuity and the positive-time interior supersolution property are used, independently of the boundary function and the form of initial data.
\end{lemma}
\begin{proof}
Add a constant to the test so that $\overline v(t_0,0)=\psi(t_0,0)$. Choose $\delta>0$ sufficiently small that $[t_0-\delta,t_0+\delta]\subset(0,T)$ and $\overline v-\psi\ge0$ on the closed cylinder
\[
 K_\delta=[t_0-\delta,t_0+\delta]\times[0,\delta].
\]
Fix $\rho>0$ and set
\[
 \widehat\psi(t,y)=\psi(t,y)-\rho\{y^4+(t-t_0)^2\},\qquad
 Z=\overline v-\widehat\psi.
\]
Then $Z\ge0$, with its only zero at $(t_0,0)$. Strictification does not change the time derivative or the first two spatial derivatives there. On both time sides and the side $y=\delta$, $Z$ has a uniform strictly positive lower bound.

For $\varepsilon>0$, consider on $K_\delta\cap\{y>0\}$
\[
 Z_\varepsilon(t,y)=Z(t,y)+\frac{\varepsilon}{y}.
\]
It tends to positive infinity as $y\downarrow0$, so it attains a minimum. On the other hand, evaluation at $(t,y)=(t_0,\sqrt\varepsilon)$ and continuity give
\[
 \inf Z_\varepsilon
 \le Z(t_0,\sqrt\varepsilon)+\sqrt\varepsilon\longrightarrow0.
\]
For sufficiently small $\varepsilon$, a minimizing point $(t_\varepsilon,y_\varepsilon)$ therefore avoids these cylinder sides and satisfies $y_\varepsilon>0$, so it is interior in space and time. At these points, $0\le Z\le Z_\varepsilon$ tends to zero, and the unique zero of $Z$ is $(t_0,0)$. Hence
\begin{equation}\label{eq:interior-contact-limit}
 (t_\varepsilon,y_\varepsilon)\longrightarrow(t_0,0).
\end{equation}

After addition of a constant, $\psi_\varepsilon(t,y)=\widehat\psi(t,y)-\varepsilon/y$ touches $\overline v$ from below at this interior point. Write its derivatives as $p_\varepsilon,q_\varepsilon,X_\varepsilon$ and set
$k_\varepsilon=\varepsilon/y_\varepsilon^2\ge0$.
Smoothness of the fixed function $\widehat\psi$ and \eqref{eq:interior-contact-limit} give
\begin{equation}\label{eq:contact-derivatives}
 p_\varepsilon=p+o(1),\qquad
 q_\varepsilon=q+k_\varepsilon+o(1),\qquad
 X_\varepsilon=X-\frac{2k_\varepsilon}{y_\varepsilon}+o(1).
\end{equation}
The interior supersolution inequality yields
\begin{equation}\label{eq:interior-super-natural}
 p_\varepsilon\ge
 \mathcal{A}(y_\varepsilon)X_\varepsilon
 -\mathcal{D}(y_\varepsilon)q_\varepsilon
 +\mathcal{B}(y_\varepsilon)|q_\varepsilon|.
\end{equation}
Using $|q+k_\varepsilon+o(1)|\ge k_\varepsilon-|q|-o(1)$ and collecting the other bounded terms gives
\[
 p_\varepsilon\ge-C+
 \left\{\mathcal{B}(y_\varepsilon)-\mathcal{D}(y_\varepsilon)
 -\frac{2\mathcal{A}(y_\varepsilon)}{y_\varepsilon}\right\}k_\varepsilon+o(1).
\]
By \eqref{eq:coefficient-boundary-limits} and \eqref{eq:diffusion-over-y}, the expression in braces tends to $B_0>0$. Since $p_\varepsilon$ is bounded, so is $k_\varepsilon$. Pass to a subsequence with $k_\varepsilon\to k\ge0$. Then
\[
 q_\varepsilon\to q+k,\qquad
 \mathcal{A}(y_\varepsilon)X_\varepsilon\to0,\qquad
 \mathcal{D}(y_\varepsilon)q_\varepsilon\to0.
\]
Passing to the limit in \eqref{eq:interior-super-natural} gives
$p\ge B_0|q+k|$.
If $q\ge0$, then $|q+k|\ge q$; if $q<0$, then $|q+k|\ge0=q^+$. Both cases imply \eqref{eq:natural-constraint}.
\end{proof}

We now prove Proposition~\ref{prop:effective-boundary}, stated in the introduction.
\begin{proof}
For the subsolution, denote the contact value by $r$. If $q\ge0$, \eqref{eq:root-sign} gives
\[
 \min\{p-B_0q,F_{\rm bc}(t_0,r,p)\}\le0
 \quad\Longleftrightarrow\quad
 p\le\max\{B_0q,h(t_0,r)\}=H(t_0,r,q).
\]
If $q<0$, set $\widetilde\psi(t,y)=\psi(t,y)-qy$. Since $qy\le0$,
\[
 \underline v-\widetilde\psi
 =\underline v-\psi+qy\le\underline v-\psi,
\]
with equality at $y=0$, this is another upper test at the same point, with data $(r,p,0)$. Its relaxed condition gives $\min\{p,F_{\rm bc}(t_0,r,p)\}\le0$, or
$p\le\max\{0,h(t_0,r)\}=H(t_0,r,q)$.
Conversely, if $p\le H(t_0,r,q)$, then, since
$H(t_0,r,q)\le\max\{B_0|q|,h(t_0,r)\}$,
either $p\le B_0|q|$ or $p\le h(t_0,r)$, so the relaxed minimum condition holds.

For the supersolution, Lemma~\ref{lem:natural-boundary} gives $p\ge B_0q^+$. For any $M>0$, $\widetilde\psi(t,y)=\psi(t,y)-My$ remains a lower test:
\[
 \overline v-\widetilde\psi=\overline v-\psi+My
 \ge\overline v-\psi,
\]
with equality on the boundary. The time slope remains $p$ and the spatial slope becomes $q-M$. Choose $M$ so large that $p-B_0|q-M|<0$. The relaxed maximum condition forces $F_{\rm bc}(t_0,r,p)\ge0$, hence $p\ge h(t_0,r)$. Combining this with the boundary constraint of Lemma~\ref{lem:natural-boundary} gives \eqref{eq:effective-super}. Conversely, the effective condition implies $p\ge h(t_0,r)$ and thus $F_{\rm bc}(t_0,r,p)\ge0$, immediately giving the relaxed maximum condition.
\end{proof}

\begin{remark}[Realizing locations for closed semijets]\label{rem:closed-jet-location}
Proposition~\ref{prop:effective-boundary} concerns boundary-contact tests, equivalently relative boundary semijets.
For closed semijets, the corresponding inequalities must be passed to the limit according to the locations of their realizing sequences.
If the realizing points lie on the boundary, continuity passes $p\le H$ or $p\ge H$ to the limit.
If they lie in the interior, the directly inherited condition is $p-B_0|q|\le0$ or $p-B_0|q|\ge0$.
For a mixed sequence, pass to a subsequence and use the inequality corresponding to its realizing locations.
The doubling-variable argument below treats these two types of realizing sequences separately.

\end{remark}

%% file: sections/05_comparison.tex
\section{Comparison for the full initial--boundary value problem}\label{sec:fourth-comparison}

We prove comparison on the entire half-line, using the weighted relaxed definition at zero and coefficient bounds (H3) and solution growth (H5) at infinity. After doubling variables, we distinguish closed jets realized in the interior from those realized on the boundary, and bring their inherited inequalities into a common operator estimate.

We now prove Theorem~\ref{thm:fourth-comparison}, stated in the introduction.

\subsection{Localization at infinity preserving the boundary conditions}

Fix \(S\in(0,T)\) and take \(m>\max\{p_S,1\}\), where \(p_S\) is the growth exponent in \textup{(H5)}. Choose \(\Psi\in C^2([0,\infty))\) satisfying
\[
 \Psi\ge1,\qquad \Psi=1\quad\text{in a neighborhood of zero},\qquad
 \Psi(x)=1+x^m\quad(x\ge2).
\]
By \textup{(H3)}, for \(x\ge2\),
\[
 \frac{a(x)|\Psi''(x)|+b(x)|\Psi'(x)|}{\Psi(x)}
 \le C\frac{(1+x^2)x^{m-2}+(1+x)x^{m-1}}{1+x^m}\le C.
\]
The numerator vanishes near zero and the ratio is bounded on the transition compact set. Hence one can choose \(K\ge0\) such that
\begin{equation}\label{eq:fourth-lyapunov-ratio}
 a(x)|\Psi''(x)|+b(x)|\Psi'(x)|\le K\Psi(x),\qquad x>0.
\end{equation}
Set
\begin{equation}\label{eq:fourth-far-perturbation}
 W(t,x)=e^{Kt}\Psi(x),\qquad
 \underline u_\rho=\underline u-\rho W,\qquad
 \overline u_\rho=\overline u+\rho W,\qquad \rho>0.
\end{equation}
Then
\begin{equation}\label{eq:fourth-W-inequality}
 W_t-a|W_{xx}|-b|W_x|\ge0.
\end{equation}

If \(\phi\) touches \(\underline u_\rho\) from above, then \(\phi+\rho W\) touches \(\underline u\) from above. The interior subsolution property and \(\big||\xi+\zeta|-|\xi|\big|\le|\zeta|\) give
\[
 \phi_t-a\phi_{xx}-b|\phi_x|
 \le\rho\{a|W_{xx}|+b|W_x|-W_t\}\le0.
\]
For a lower test of \(\overline u_\rho\), use \(\phi-\rho W\) to obtain the interior supersolution inequality similarly.

Near zero, \(W(t,x)=e^{Kt}\), so it has no spatial derivatives in the weighted coordinate either. Write the effective threshold as
\[
 H(t,r,q)=\max\{h(t,r),B_0q^+\}.
\]
It is nonincreasing in \(r\). For upper boundary test data \((p,q,X)\) of \(\underline u_\rho\), the effective condition gives
\[
 p+\rho Ke^{Kt}
 \le H\bigl(t,\underline u_\rho(t,0)+\rho e^{Kt},q\bigr)
 \le H\bigl(t,\underline u_\rho(t,0),q\bigr).
\]
Similarly, lower boundary test data of \(\overline u_\rho\) satisfy
\[
 p-\rho Ke^{Kt}
 \ge H\bigl(t,\overline u_\rho(t,0)-\rho e^{Kt},q\bigr)
 \ge H\bigl(t,\overline u_\rho(t,0),q\bigr).
\]
Thus both boundary inequalities are preserved. Equivalence of the effective and relaxed forms shows that \(\underline u_\rho,\overline u_\rho\) remain a sub- and a supersolution in the original definition. At the initial time,
\begin{equation}\label{eq:fourth-perturbed-initial}
 \underline u_\rho(0,x)\le g(x)-\rho\Psi(x),\qquad
 \overline u_\rho(0,x)\ge g(x)+\rho\Psi(x).
\end{equation}
Only these two inequalities are needed; the perturbed functions need not have equal initial data.

Since \(m>p_S\),
\begin{equation}\label{eq:fourth-coercivity}
 \sup_{0\le t\le S}\underline u_\rho(t,x)\longrightarrow-\infty,
 \qquad
 \inf_{0\le t\le S}\overline u_\rho(t,x)\longrightarrow+\infty
 \quad(x\to\infty).
\end{equation}
Perturbing both functions controls the two independent spatial directions after doubling.

\subsection{Strictification, doubled maxima, and the order of parameters}

\begin{proof}[Proof of Theorem~\ref{thm:fourth-comparison}]
Suppose \(\underline u-\overline u\) is positive somewhere. By continuity, the time can be chosen as \(t_*\in(0,T)\). Choose \(t_*<S<T\), construct \(W\) as above, and fix sufficiently small \(\rho>0\) so that \(\underline u_\rho-\overline u_\rho\) is still positive at that point. In the coordinates \(y=s(x)\), \(x=\chi(y)\), write
\[
 \underline v(t,y)=\underline u_\rho(t,\chi(y)),\qquad
 \overline v(t,y)=\overline u_\rho(t,\chi(y)).
\]
Using the transformed coefficients in \eqref{eq:transformed-coefficients}, set
\begin{equation}\label{eq:fourth-L-comparison}
 \mathcal L(y,q,X)=\mathcal{A}(y)X-\mathcal{D}(y)q+\mathcal{B}(y)|q|,
 \qquad \mathcal L(0,q,X)=B_0|q|.
\end{equation}

For sufficiently small \(\delta,\eta>0\), put
\begin{equation}\label{eq:fourth-strictification}
 \sigma(t)=\delta t+\frac{\eta}{S-t},\qquad
 \widetilde v(t,y)=\underline v(t,y)-\sigma(t),\qquad 0\le t<S,
\end{equation}
so that \(\widetilde v-\overline v\) remains positive somewhere. By \eqref{eq:fourth-coercivity} and \(\sigma(t)\to\infty\) as \(t\uparrow S\), there is a positive maximum
\[
 M=\max_{[0,S)\times[0,\infty)}(\widetilde v-\overline v)>0.
\]
Let \((t_0,y_0)\) be a maximizing point and \(G(y)=g(\chi(y))\). Then
\[
 \widetilde v(0,y)-\overline v(0,y)
 \le-2\rho\Psi(\chi(y))-\frac{\eta}{S}
 \le-2\rho-\frac{\eta}{S}<0,
\]
Hence \(t_0>0\). Transferring tests gives the strict interior inequality
\begin{equation}\label{eq:fourth-strict-interior}
 p-\mathcal L(y,q,X)\le-\delta,\qquad y>0.
\end{equation}
At zero, \(\sigma'\ge\delta\) and state monotonicity of \(H\) similarly yield
\begin{equation}\label{eq:fourth-strict-boundary}
 p\le H(t,\widetilde v(t,0),q)-\delta
\end{equation}
for every actual upper boundary test.

First use \eqref{eq:fourth-coercivity} to choose a compact interval \(J_\rho=[0,R_\rho]\) such that, whenever at least one of \(y,z\) lies outside it, for \(t,s\in[0,S]\) we have
\begin{equation}\label{eq:fourth-far-product-gap}
 \widetilde v(t,y)-\overline v(s,z)<M-2.
\end{equation}
Here \(\widetilde v\) is understood as \(-\infty\) at \(t=S\). The coefficient constants and exponent \(\theta>1/2\) below are chosen on a fixed compact interval containing \(J_\rho\) and a relative neighborhood of it. They are fixed before the spatial smoothing parameter.

Fix \(0<\kappa\le1\), let \(\lambda\to\infty\), and set
\begin{equation}\label{eq:fourth-penalty-scales}
 \varepsilon=\lambda^{-\ell},\qquad \tau=\lambda^{-2},\qquad
 \ell>\max\left\{1,\frac1{2\theta-1}\right\},\qquad
 f_\varepsilon(d)=\sqrt{d^2+\varepsilon^2}-\varepsilon.
\end{equation}
If \(y_0=0\), set
\begin{equation}\label{eq:fourth-boundary-tilt}
 r_-=\widetilde v(t_0,0),\qquad r_+=\overline v(t_0,0),\qquad
 k=\frac{h(t_0,r_+)^+}{B_0},\qquad c=-k.
\end{equation}
Then \(r_->r_+\). If \(y_0>0\), set \(c=0\). Consider
\begin{align}\label{eq:fourth-doubled-function}
 \Phi_\lambda(t,y,s,z)
 ={}&\widetilde v(t,y)-\overline v(s,z)
 -\lambda f_\varepsilon(y-z)-c(y-z)-\frac{(t-s)^2}{2\tau}\notag\\
 &-\kappa\bigl\{(t-t_0)^2+(s-t_0)^2+(y-y_0)^2+(z-y_0)^2\bigr\}.
\end{align}
Since \(f_\varepsilon(d)\ge|d|-\varepsilon\), for \(\lambda>|c|\),
\[
 \lambda f_\varepsilon(d)+cd
 \ge(\lambda-|c|)|d|-\lambda\varepsilon\ge-\lambda\varepsilon.
\]
For large \(\lambda\), also \(\lambda\varepsilon<1\). Combining \eqref{eq:fourth-far-product-gap} with the time barrier, \(\Phi_\lambda\) attains a maximum on the full product domain, with value at least its central value \(M\). Both spatial coordinates lie in \(J_\rho\), and the time coordinate \(t\) stays away from \(S\).

Write the maximum point as \((t_\lambda,y_\lambda,s_\lambda,z_\lambda)\), set \(d_\lambda=y_\lambda-z_\lambda\), and put
\[
 Q_\lambda=(t_\lambda-t_0)^2+(s_\lambda-t_0)^2
 +(y_\lambda-y_0)^2+(z_\lambda-y_0)^2.
\]
On the chosen compact cylinder, \(\overline v\) is uniformly continuous. The definition of the diagonal maximum and \(\Phi_\lambda\ge M\) give
\begin{equation}\label{eq:fourth-maximum-estimates}
 \lambda f_\varepsilon(d_\lambda)
 +\frac{(t_\lambda-s_\lambda)^2}{2\tau}+\kappa Q_\lambda
 \le\omega\bigl(|d_\lambda|+|t_\lambda-s_\lambda|\bigr)+|c||d_\lambda|,
\end{equation}
where \(\omega\) is a modulus of uniform continuity. Boundedness of the right-hand side and \(f_\varepsilon(d)\ge|d|-\varepsilon\) first give \(d_\lambda\to0\); then \(\tau\to0\) gives \(t_\lambda-s_\lambda\to0\). Substitution back yields
\[
 \lambda f_\varepsilon(d_\lambda)\to0,\qquad Q_\lambda\to0
 \quad(\kappa\text{ fixed}).
\]
Since \(d^2=f_\varepsilon(d)\{f_\varepsilon(d)+2\varepsilon\}\), we further obtain
\begin{equation}\label{eq:fourth-lambda-distance}
 \lambda|d_\lambda|
 \le\lambda f_\varepsilon(d_\lambda)
 +\sqrt{2(\lambda\varepsilon)\lambda f_\varepsilon(d_\lambda)}\longrightarrow0.
\end{equation}
Thus the maximum points converge to \((t_0,y_0,t_0,y_0)\).

We must exclude doubled times on the initial face. If along a subsequence \(t_\lambda=0\) or \(s_\lambda=0\), both times tend to zero. Spatial compactness and \(d_\lambda\to0\) give a further subsequence on which both spatial coordinates tend to some \(\widehat y\). The spatial smoothing and localization penalties are nonnegative, while \(cd_\lambda\to0\), so
\[
 \limsup\Phi_\lambda
 \le\widetilde v(0,\widehat y)-\overline v(0,\widehat y)
 \le-2\rho-\frac{\eta}{S}<0,
\]
contradicting \(\Phi_\lambda\ge M>0\). For large \(\lambda\), both times are therefore positive and eventually lie in \((t_0/2,S)\). If \(y_0>0\), both spatial points are eventually interior as well.

\subsection{Jets, matrix estimates, and boundary contacts}

View \(\widetilde v\) and \(-\overline v\) as upper semicontinuous functions of two space--time variables. Extend them by \(-\infty\) to the negative spatial half-line and apply the Euclidean second-order theorem of sums \cite{CIL1992} relative to the closed half-line. The resulting full second-order jets project to parabolic jets: time-quadratic and mixed space--time terms in the full expansion satisfy
\[
 h^2+|hk|=o(|h|+k^2),\qquad(h,k)\to(0,0),
\]
and are absorbed into the parabolic remainder. The same holds for subjets and closures.

Set \(\Xi_\lambda=c+\lambda f_\varepsilon'(d_\lambda)\). We obtain
\begin{equation}\label{eq:fourth-comparison-jets}
 (p_1,q_1,X_\lambda)\in\overline{\mathcal P}^{2,+}\widetilde v(t_\lambda,y_\lambda),
 \qquad
 (p_2,q_2,Y_\lambda)\in\overline{\mathcal P}^{2,-}\overline v(s_\lambda,z_\lambda),
\end{equation}
where
\begin{align}\label{eq:fourth-jet-components}
 q_1&=\Xi_\lambda+2\kappa(y_\lambda-y_0),&
 q_2&=\Xi_\lambda-2\kappa(z_\lambda-y_0),\notag\\
 p_1&=\frac{t_\lambda-s_\lambda}{\tau}+2\kappa(t_\lambda-t_0),&
 p_2&=\frac{t_\lambda-s_\lambda}{\tau}-2\kappa(s_\lambda-t_0).
\end{align}
In particular, for fixed \(\kappa\),
\begin{equation}\label{eq:fourth-time-jet-difference}
 p_1-p_2=2\kappa\{(t_\lambda-t_0)+(s_\lambda-t_0)\}\longrightarrow0.
\end{equation}

The spatial penalty has Hessian
\[
 M_\lambda=\lambda f_\varepsilon''(d_\lambda)
 \begin{pmatrix}1&-1\\-1&1\end{pmatrix}+2\kappa I_2.
\]
For each fixed set \(\lambda,\varepsilon,\tau,\kappa\), choose Ishii's auxiliary parameter \(\mu_\lambda>0\) so that the norm of the squared full-Hessian term is at most \(\lambda^{-1}\). Evaluate the matrix upper bound on the vector with zero time components and spatial components \((\sqrt{\mathcal{A}(y_\lambda)},\sqrt{\mathcal{A}(z_\lambda)})\). This gives
\begin{align}\label{eq:fourth-diffusion-matrix-bound}
 \mathcal{A}(y_\lambda)X_\lambda-\mathcal{A}(z_\lambda)Y_\lambda
 \le{}&\lambda f_\varepsilon''(d_\lambda)
 \bigl|\sqrt{\mathcal{A}(y_\lambda)}-\sqrt{\mathcal{A}(z_\lambda)}\bigr|^2\notag\\
 &+2\kappa\{\mathcal{A}(y_\lambda)+\mathcal{A}(z_\lambda)\}+o_\lambda(1).
\end{align}
The coefficients are bounded on the fixed compact set, and the auxiliary parameter is chosen after each set of penalty parameters has been fixed. The squared-Hessian contribution is therefore included in the stated error.

We now apply the equations to boundary closed jets in \eqref{eq:fourth-comparison-jets}. Fix \(\lambda\), then pass to a subsequence of each realizing sequence. For interior realizing points, the strict interior subsolution or supersolution inequality passes along the sequence. If the limiting spatial point is zero, continuous extension of the interior operator gives, respectively,
\[
 p_1-B_0|q_1|\le-\delta,
 \qquad p_2-B_0|q_2|\ge0.
\]
Here \(\lambda\) is fixed first, and the inequalities are then passed along the realizing sequence; every jet component converges to a finite value. For boundary realizing points, use the effective condition along that boundary subsequence and then pass to the limit by continuity of \(H\). This corresponds to using the interior operator limit for interior realizing sequences.

If \(y_0>0\), the maximum points are eventually interior and no extra boundary argument is needed. Suppose \(y_0=0\). If the subsolution jet is boundary-realized, then \(y_\lambda=0\), \(d_\lambda=-z_\lambda\le0\), and \eqref{eq:fourth-jet-components} gives \(q_1\le-k\). Since \(r_->r_+\), \(h\) is nonincreasing in its state variable, and the contact value tends to \(r_-\),
\[
 H(t_\lambda,\widetilde v(t_\lambda,0),q_1)
 \le h(t_0,r_+)^++o_\lambda(1)
 =B_0k+o_\lambda(1)
 \le B_0|q_1|+o_\lambda(1).
\]
Combining with the strict boundary inequality gives
\begin{equation}\label{eq:fourth-unified-sub}
 p_1-\mathcal L(y_\lambda,q_1,X_\lambda)
 \le-\delta+o_\lambda(1).
\end{equation}

If the supersolution jet is boundary-realized, then \(z_\lambda=0\), \(d_\lambda=y_\lambda\ge0\), hence \(q_2\ge-k\). If \(q_2\ge0\), then \(H\ge B_0q_2=B_0|q_2|\). If \(q_2<0\), then \(k>0\) and \(B_0|q_2|\le B_0k=h(t_0,r_+)\). Continuity yields
\[
 H(s_\lambda,\overline v(s_\lambda,0),q_2)
 \ge h(s_\lambda,\overline v(s_\lambda,0))
 =h(t_0,r_+)+o_\lambda(1)
 \ge B_0|q_2|+o_\lambda(1).
\]
Therefore
\begin{equation}\label{eq:fourth-unified-super}
 p_2-\mathcal L(z_\lambda,q_2,Y_\lambda)\ge-o_\lambda(1).
\end{equation}
Interior-realized jets already satisfy the same estimates. Thus
\eqref{eq:fourth-unified-sub}--\eqref{eq:fourth-unified-super}
hold for both chosen jets.

\subsection{Coefficient errors and the contradiction}

Since \(1/2<\theta\le1\),
\[
 f_\varepsilon''(d)=\frac{\varepsilon^2}{(d^2+\varepsilon^2)^{3/2}},\qquad
 f_\varepsilon''(d)|d|^{2\theta}\le C_\theta\varepsilon^{2\theta-1}.
\]
The H\"older condition on the weighted square-root diffusion and \eqref{eq:fourth-diffusion-matrix-bound} therefore give
\begin{equation}\label{eq:fourth-diffusion-error}
 \mathcal{A}(y_\lambda)X_\lambda-\mathcal{A}(z_\lambda)Y_\lambda
 \le C_\rho\lambda\varepsilon^{2\theta-1}+C_\rho\kappa+o_\lambda(1).
\end{equation}
The constant \(C_\rho\) comes from the previously fixed compact set and is independent of \(\kappa,\lambda\).

The main penalty term for the correction drift is controlled by the one-sided Lipschitz assumption:
\[
 -\lambda\{\mathcal{D}(y_\lambda)-\mathcal{D}(z_\lambda)\}
 f_\varepsilon'(d_\lambda)
 \le C_\rho\lambda|d_\lambda|\longrightarrow0.
\]
Here \(f_\varepsilon'(d)\) has the sign of \(d\) and \(|f_\varepsilon'|\le1\). The tilt contributes
\(-c\{\mathcal{D}(y_\lambda)-\mathcal{D}(z_\lambda)\}=o_\lambda(1)\),
and the localization gradients contribute at most \(C_\rho\kappa\). Hence
\begin{equation}\label{eq:fourth-drift-error}
 -\mathcal{D}(y_\lambda)q_1+\mathcal{D}(z_\lambda)q_2
 \le C_\rho\kappa+o_\lambda(1).
\end{equation}
Finally, the Lipschitz condition on \(\mathcal{B}\), \(|f_\varepsilon'|\le1\), and \eqref{eq:fourth-lambda-distance} give
\begin{align}\label{eq:fourth-Hamiltonian-error}
 \mathcal{B}(y_\lambda)|q_1|-\mathcal{B}(z_\lambda)|q_2|
 &\le|\mathcal{B}(y_\lambda)-\mathcal{B}(z_\lambda)|\,|\Xi_\lambda|
   +C_\rho\kappa\notag\\
 &\le C_\rho\lambda|d_\lambda|+C_\rho\kappa+o_\lambda(1)
 \le C_\rho\kappa+o_\lambda(1).
\end{align}

Subtract the jet inequalities and use \eqref{eq:fourth-time-jet-difference} and the three preceding error estimates to obtain
\[
 \delta
 \le\mathcal L(y_\lambda,q_1,X_\lambda)
     -\mathcal L(z_\lambda,q_2,Y_\lambda)-(p_1-p_2)+o_\lambda(1)
 \le C_\rho\kappa+C_\rho\lambda\varepsilon^{2\theta-1}+o_\lambda(1).
\]
Keep \(\rho,\delta,\eta\) fixed, choose \(\kappa>0\) so small that \(C_\rho\kappa<\delta/2\), and then let \(\lambda\to\infty\). Since \(\ell(2\theta-1)>1\), we have \(\lambda\varepsilon^{2\theta-1}\to0\), a contradiction. The original difference cannot be positive anywhere, proving the theorem.
\end{proof}

\begin{remark}[Growth assumptions and localization]\label{rem:fourth-growth}
The proof uses the ratio bound in \eqref{eq:fourth-lyapunov-ratio}. Under the common assumption \textup{(H3)}, the factor \(e^{Kt}\) absorbs this ratio, allowing arbitrary finite polynomial growth in \textup{(H5)}. If the additional growth orders \(a=O(x^{\alpha_\infty})\), \(b=O(x^{\beta_\infty})\) are specified at infinity and one can choose
\(p_S<m<\min\{2-\alpha_\infty,1-\beta_\infty\}\),
then the simpler perturbation \(\Psi+K_\Psi t\) also works. This exponent condition ensures that a linear-in-time perturbation suffices to control the far field.
\end{remark}

\begin{remark}[Control of time-doubling errors by the root function]\label{rem:fourth-time-root}
Time doubling produces
\[
 p_1=\frac{t_\lambda-s_\lambda}{\tau}+O(\kappa),\qquad
 p_2=\frac{t_\lambda-s_\lambda}{\tau}+O(\kappa).
\]
Although \(p_1-p_2\to0\), the individual time components may be unbounded.
Direct use of time continuity of \(F_{\rm bc}\) requires control of these slopes; the root function separates them from a finite threshold.
It rewrites the boundary condition as a comparison of \(p\) with \(h(t,r)\).
As the contact time and state tend to \(t_0,r_0\), respectively,
\(h(t,r)=h(t_0,r_0)+o(1)\).
This gives the time-error control required in the boundary-contact estimates.
For example, if \(F_{\rm bc}(t,r,p)=p+f(r)-\ell(t)\), with \(f\) continuous and nondecreasing and \(\ell\) continuous, then \(h(t,r)=\ell(t)-f(r)\) provides this mechanism.
\end{remark}

\begin{corollary}[Uniqueness]\label{cor:fourth-uniqueness}
Under Theorem~\ref{thm:fourth-comparison}, for fixed initial data \(g\), there is at most one continuous weighted relaxed solution satisfying \textup{(H4)--(H5)}.
\end{corollary}
\begin{proof}
Apply comparison with the two solutions as sub- and supersolution, then interchange them to obtain both inequalities.
\end{proof}

%% file: sections/06_counterexamples.tex
\section{Ordinary tests and weighted boundary information}\label{sec:counterexamples}

\subsection{Failure of comparison with common initial data}

The following counterexample compares two boundary definitions in the ordinary and weighted coordinates and shows that changing the test class changes the boundary problem.

We prove Proposition~\ref{prop:ordinary-counter}, stated in the introduction.

\begin{proof}
Let \(s(x)=x^{1-\beta}/(1-\beta)\).
Choose a smooth cutoff \(\zeta\) with
\(0\le\zeta\le1\), \(\zeta=1\) on \([0,1]\), and \(\zeta=0\) on \([2,\infty)\), and define
\begin{equation}\label{eq:counter-coefficients}
a(x)=\zeta(s(x))x^\alpha+1-\zeta(s(x)),\qquad
b(x)=\zeta(s(x))x^\beta+1-\zeta(s(x)).
\end{equation}
They are smooth and strictly positive in the interior, equal \(1\) at infinity, and satisfy the common coefficient growth condition.
Write \(w(t)=1-e^{-t}\) and set
\begin{equation}\label{eq:counter-pair}
\underline u(t,x)=\max\{w(t)-s(x),0\},\qquad
\overline u(t,x)=0.
\end{equation}
Clearly, \(0\le\underline u\le1\); both functions are continuous and satisfy
\(\underline u(0,x)=\overline u(0,x)=0\).
On every finite time interval, the positive set of \(\underline u\) is contained in \(s(x)<1\), where the coefficients are exact powers.
For the smooth function \(f(t,x)=w(t)-s(x)\),
\[
f_t=e^{-t},\qquad f_x=-x^{-\beta},\qquad
f_{xx}=\beta x^{-\beta-1}.
\]
Thus, on \(s(x)<1\),
\begin{equation}\label{eq:counter-interior}
f_t-af_{xx}-b|f_x|
=e^{-t}-\beta x^{\alpha-\beta-1}-1\le0.
\end{equation}
The zero function is also an interior subsolution.
The maximum of two subsolutions is again a viscosity subsolution: a test touching the maximum from above also touches any function attaining the maximum at that point from above.
Consequently, \(\underline u\) satisfies the interior inequality at \(f=0\) as well.
On \(s(x)\ge1\), it is locally zero.
Moreover, \(\overline u=0\) is an interior classical solution, hence a supersolution.

We now check the ordinary boundary condition.
Fix \(t_0>0\). If an ordinary test \(\phi\) touches \(\underline u\) from above at \((t_0,0)\),
restriction to \(x=0\) gives
\(p=\phi_t(t_0,0)=w'(t_0)\).
Hence
\[
F_{\rm bc}(t_0,\underline u(t_0,0),p)
=w(t_0)+w'(t_0)-1=0,
\]
which suffices for the ordinary relaxed subsolution condition.
If \(\phi\) touches \(\overline u\) from below, restriction to the boundary similarly gives \(p=0\), and therefore
\[
\max\{p,F_{\rm bc}(t_0,0,p)\}=\max\{0,-1\}=0.
\]
The supersolution condition holds. However,
\[
\underline u(t,0)=1-e^{-t}>0=\overline u(t,0),\qquad t>0,
\]
so comparison fails. By continuity, a positive difference also occurs in an interior region near zero.
\end{proof}

\begin{remark}[Weighted tests exclude the preceding supersolution]\label{rem:weighted-excludes}
The function \(\overline u=0\) is not a weighted relaxed supersolution in the sense of this paper.
For any \(M>0\), \(\phi(t,x)=-Ms(x)\) touches the zero function from below at the zero endpoint,
with weighted data \(p=0,q=-M\).
Since \(B_0=1\) in this example,
\[
\max\{p-B_0|q|,F_{\rm bc}(t,0,p)\}
=\max\{-M,-1\}<0.
\]
This violates the weighted supersolution definition, showing that the two test classes give different conclusions for this function.
\end{remark}

\subsection{The drift effect retained by weighted slopes}

Take \(\beta=1/2\), so that \(s(x)=2\sqrt x\). For \(\phi(t,x)=q s(x)\),
\[
x^{1/2}\phi_x=q.
\]
Thus, even though \(b(x)\to0\), we still have \(b(x)|\phi_x|\to B_0|q|\).
For example, if \(a(x)=x^2\), then \(a\phi_{xx}\to0\).
Here the singularity of \(\phi_x\) matches the degenerating coefficient and retains information that ordinary finite-slope tests may miss.
These weighted slopes belong to test functions and are used to check boundary inequalities for the solution.

%% file: sections/07_discussion.tex
\section{Supplementary calculation for a general drift coordinate}\label{sec:discussion}
For a general positive drift coefficient, one may formally consider the drift-normalizing coordinate
\[
 s_b(x)=\int_0^x\frac{dz}{b(z)},
\]
provided that this integral is finite at zero.
If $b$ is $C^1$ in the interior, the substitution $u(t,x)=v(t,s_b(x))$ transforms the interior equation into
\[
 v_t-\frac{a}{b^2}v_{yy}+\frac{ab'}{b^2}v_y-|v_y|=0,
 \qquad x=s_b^{-1}(y).
\]
The corresponding weighted derivative is $b(x)\partial_x$.
For the exact power law $b(x)=B_0x^\beta$, we have $s_b=s/B_0$, recovering the coordinate of this paper up to normalization of the spatial slope.

This transformation removes the variable coefficient of the absolute-value term but introduces a correction drift involving $b'$.
For example, if both the transformed diffusion
$\mathsf A(y)=(a/b^2)(s_b^{-1}(y))$ and correction drift
$\mathsf C(y)=(ab'/b^2)(s_b^{-1}(y))$ tend to zero at the boundary,
and $\mathsf A(y)=o(y)$, then the estimate used to move a boundary contact into the interior and derive the supersolution boundary constraint has the same favorable limits.
The comparison argument additionally requires suitable H\"older control of $\sqrt{\mathsf A}$ and a one-sided difference estimate for $\mathsf C$.
Thus, using this coordinate for general coefficients requires simultaneous verification of interior differentiability of $b$, the boundary limits of the transformed coefficients, and the difference conditions just described.
The drift-normalizing coordinate is obtained by integrating $1/b$; the Feller scale density is instead given by an exponential integral of the drift-to-diffusion ratio.

%% file: acknowledgements.tex
\section*{Acknowledgements}
The author sincerely thanks Professor Jiguang Bao for his guidance, especially his detailed suggestions on the structure of the paper, the organization of the abstract and introduction, and the presentation of the main results.

%% file: ai_statement.tex
\section*{Use of generative artificial intelligence}
During the preparation of this manuscript, the author used ChatGPT to improve the wording, clarity, and organization of the exposition and to translate the manuscript. ChatGPT was also used to check selected proofs and to address isolated, nonessential gaps in the proofs. The author has re-reviewed the manuscript and takes full responsibility for its content.

%% file: references.tex
\renewcommand{\refname}{References}